\documentclass[11pt]{amsart}
\newif\ifpreprint \preprinttrue
\ifpreprint\usepackage[margin=1in]{geometry}\fi
\usepackage{amssymb}
\usepackage{enumitem}
\usepackage{booktabs}
\usepackage{array}
\usepackage{tikz}
\usetikzlibrary{calc,decorations.pathreplacing}
\usepackage[hidelinks]{hyperref}

\newtheorem{theorem}{Theorem}[section]
\newtheorem{lemma}[theorem]{Lemma}
\newtheorem{corollary}[theorem]{Corollary}
\newtheorem{claim}{Claim}[theorem]

\newtheorem*{conjecture*}{Conjecture}
\theoremstyle{definition}
\newtheorem{observation}[theorem]{Observation}
\theoremstyle{remark}
\newtheorem{remark}[theorem]{Remark}
\newtheorem{question}[theorem]{Question}

\definecolor{cred}{RGB}{196,30,40}
\definecolor{cblue}{RGB}{20,80,190}
\tikzset{
  vtx/.style={circle,fill=black,inner sep=0pt,minimum size=4.4pt},
  redE/.style={cred,line width=0.8pt},
  blueE/.style={cblue,line width=0.8pt,dash pattern=on 3.2pt off 1.8pt},
  redT/.style={cred!60,line width=0.45pt},
  blueT/.style={cblue!70,line width=0.45pt,dash pattern=on 2.2pt off 1.4pt},
  hl/.style={line width=1.7pt},
  setbox/.style={draw=black!50,rounded corners=5pt,line width=0.5pt},
  lbl/.style={font=\small},
  slbl/.style={font=\footnotesize},
}

\newcommand{\cR}{\textup{red}}
\newcommand{\cB}{\textup{blue}}
\newcommand{\coderepo}{\url{https://github.com/Omm2005/c6k-ramsey-computations}}
\newcommand{\codecommit}{\href{https://github.com/Omm2005/c6k-ramsey-computations/tree/41b268019c465b10bceba0677372ea75ae5aa564}{\texttt{41b2680}}}

\title[Ramsey numbers of hexagons with pendant edges]{The Ramsey number of a
hexagon with $k$ pendant edges at one vertex is $2k+5$ for even $k\ge 4$}

\author{Om Shah}
\address{Department of Mathematics and Statistics, San Jos\'e State University, San Jos\'e, California, USA}
\email{om.shah@sjsu.edu}


\date{December 1, 2026}

\begin{document}

\begin{abstract}
Let $C_6^k$ be the hexagon ($6$-cycle) with $k$ pendant edges attached at one
of its vertices, and let $R(G)$ denote the diagonal two-colour Ramsey number
of a graph $G$. We prove that $R(C_6^k)=2k+5$ for every even $k\ge4$. Low
and Kapbasov showed that $2k+5\le R(C_6^k)\le 2k+6$ for even $k\ge2$,
determined $R(C_6^k)$ for $k\le2$ and for odd $k\ge3$ (the case $k=3$ by a
computer search), and conjectured that $R(C_6^k)=2k+6$ for every even
$k\ge2$. Our result disproves this conjecture for every even $k\ge4$,
refutes the case $n=6$ of their more general conjecture
$R(C_n^k)=R(K_{1,k+n/2})$ for $k\ge n/2$, and completes the determination of
$R(C_6^k)$ for all $k\ge1$. Our proof of the theorem is elementary and uses
no computation. Colourings of $K_{2k+5}$ in which every vertex has $k+2$
neighbours of each colour are handled by double counting. In every other
colouring some vertex has $k+3$ neighbours of one colour. There a short
lemma on bipartite graphs, which replaces the bipartite Ramsey number
$b(C_6,C_6)=6$ used by Low and Kapbasov, and a case analysis gives a
monochromatic copy.
\end{abstract}

\maketitle

\section{Introduction}\label{sec:intro}

\begin{figure}[ht]
\centering
\begin{tikzpicture}[scale=0.95]
  \foreach \i in {0,...,5} \coordinate (h\i) at ({180-60*\i}:1.05);
  \draw[line width=0.9pt] (h0)--(h1)--(h2)--(h3)--(h4)--(h5)--cycle;
  \foreach \y [count=\j] in {1.05,0.55,-0.55,-1.05}
    {\coordinate (l\j) at (-3.0,\y); \draw[line width=0.9pt] (h0)--(l\j);}
  \node at (-2.95,0.08) {$\vdots$};
  \foreach \j in {1,...,4} \node[vtx] at (l\j) {};
  \foreach \i in {0,...,5} \node[vtx] at (h\i) {};
  \draw[decorate,decoration={brace,amplitude=5pt,mirror}]
    (-3.3,1.15) -- node[left=6pt,lbl] {$k$ leaves} (-3.3,-1.15);
  \node[lbl,anchor=west,xshift=3pt] at (h0) {centre};
\end{tikzpicture}
\caption{The graph $C_6^k$: a $6$-cycle together with $k$ pendant edges at
one cycle vertex, the centre.}
\label{fig:C6k}
\end{figure}
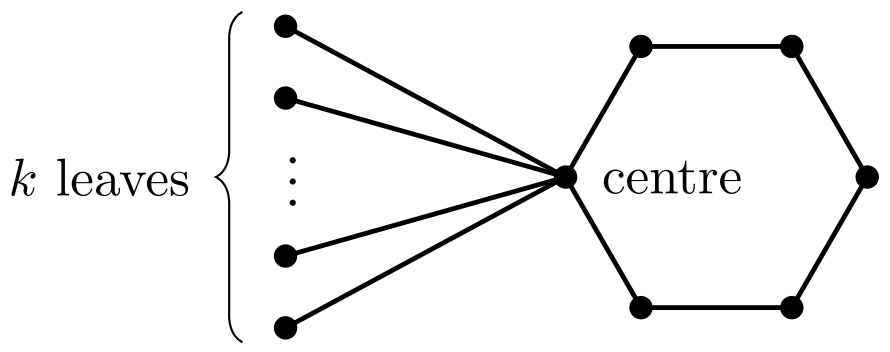

All graphs are finite and simple. For a graph $G$, the \emph{diagonal Ramsey
number} $R(G)=R(G,G)$ is the least integer $N$ such that every colouring of
the edges of the complete graph $K_N$ with the colours red and blue contains a
monochromatic copy of $G$. Copies are subgraphs, which need not be induced.
Following Low and Kapbasov~\cite{LK26}, we let $C_n^k$ denote
``a cycle $C_n$ with $k$ pendant edges at a common vertex of the cycle''.
This vertex is the \emph{centre} of $C_n^k$. Figure~\ref{fig:C6k} shows the
case $n=6$. The graph $C_6^k$ has $k+6$ vertices, and its centre has degree
$k+2$.

Exact Ramsey numbers of cycles are classical. Faudree and
Schelp~\cite{FS74} and Rosta~\cite{Ros73} proved that $R(C_n)=3n/2-1$
for even $n\ge6$. For stars, Harary~\cite{Har72} proved that
$R(K_{1,m})=2m-1$ if $m$ is even and $R(K_{1,m})=2m$ if $m$ is odd; see
also Burr and Roberts~\cite{BR73}. Low and Kapbasov studied cycles with
pendant edges. Their 2023 paper determined $R(C_n^1)$~\cite[Theorem~3]{LK23},
and their 2026 paper~\cite{LK26} found many further values. For even $k$
they proved \cite[Corollary~3.7]{LK26}
\begin{equation}\label{eq:LKbounds}
2k+5\le R(C_6^k)\le 2k+6\qquad(k\ge 2\text{ even}).
\end{equation}
They made the following two conjectures, quoted exactly as published.

\begin{conjecture*}[{\cite[Conjecture~4.1]{LK26}}]
Let $k\ge 2$ be even. Then, $R(C^k_6) = 2k + 6$.
\end{conjecture*}

\begin{conjecture*}[{\cite[Conjecture~4.2]{LK26}}]
Let $n\ge 6$ be even and $k\in\mathbb{N}$. Then,
\[
R(C_n^k)=\begin{cases}
R(K_{1,k+\frac n2}) & \text{if } k\ge \frac n2,\\[2pt]
R(C_n)+k & \text{if } 1\le k\le \frac n2-1.
\end{cases}
\]
\end{conjecture*}

Our main result determines the remaining values of $R(C_6^k)$.

\begin{theorem}[Main Theorem]\label{thm:main}
For every even integer $k\ge 4$,
\[
R(C_6^k)=2k+5 .
\]
\end{theorem}

\begin{corollary}\label{cor:all}
The values of $R(C_6^k)$ for $k\ge1$ are those in Table~\ref{tab:values}.
In particular, $R(C_6^k)=2k+5$ for every $k\ge3$. Conjecture~4.1
of~\cite{LK26} is false for every even $k\ge4$; it is true for $k=2$.
Conjecture~4.2 of~\cite{LK26} is false for $n=6$ and every even $k\ge 4$.
\end{corollary}

\begin{table}[ht]
\centering
\begin{tabular}{@{}lll>{\raggedright\arraybackslash}p{0.33\textwidth}@{}}
\toprule
$k$ & $R(C_6^k)$ & Source & Upper bound proved by\\
\midrule
$1$ & $9$ & Low--Kapbasov \cite[Theorem~3]{LK23} & hand\\
$2$ & $10$ & Low--Kapbasov \cite[Theorem~3.2]{LK26} & hand\\
$3$ & $11$ & Low--Kapbasov \cite[Theorem~3.8]{LK26} & computer search, in the proof of \cite[Lemma~3.4]{LK26}\\
odd $k\ge5$ & $2k+5$ & Low--Kapbasov \cite[Theorem~3.8]{LK26} & hand, using $b(C_6,C_6)=6$; also hand without it (Remark~\ref{rem:range})\\
even $k\ge4$ & $2k+5$ & Theorem~\ref{thm:main} & hand\\
\bottomrule
\end{tabular}
\caption{The diagonal Ramsey numbers of $C_6^k$. The last column says how
the upper bound is proved. The last row is new; Low and Kapbasov
conjectured the value $2k+6$ there.}
\label{tab:values}
\end{table}

\begin{proof}[Proof of Corollary~\ref{cor:all}]
The rows for $k\le3$ and odd $k\ge5$ are the results of Low and Kapbasov
cited in the table, and the last row is Theorem~\ref{thm:main}. Let $n=6$
and let $k\ge4$ be even. Then $k\ge n/2$, and $k+n/2=k+3$ is odd. By
Harary's formula, Conjecture~4.2 predicts $R(C_6^k)=R(K_{1,k+3})=2k+6$,
whereas Theorem~\ref{thm:main} gives $2k+5$.
\end{proof}

The lower bound in Theorem~\ref{thm:main} comes from the construction
in~\cite[Theorem~3.6]{LK26} (Lemma~\ref{lem:lower}). It also follows from a
theorem of Yu and Li on brooms. They write $B_{k,\ell}$ for the tree on
$k+\ell$ vertices formed by a path on $\ell$ vertices with $k$ leaves
attached at one end, and prove that
$R(B_{k,\ell})=2(k+\ell)-2\lceil\ell/2\rceil-1$ for $k\ge2$ and
$4\le\ell\le2k-2$ \cite[Theorem~2]{YL16}. Deleting from $C_6^k$ a cycle
edge at the centre leaves $B_{k,6}$, so $R(C_6^k)\ge R(B_{k,6})=2k+5$ for
$k\ge4$. Thus, for even $k\ge4$, closing this broom into $C_6^k$ does not
increase the Ramsey number.

The upper bounds of Low and Kapbasov start from a vertex with at least $k+3$
neighbours of one colour~\cite[Lemmas~3.4 and~3.5]{LK26}. Harary's theorem
provides such a vertex in every colouring of $K_{2k+5}$ only when $k$ is
odd. For even $k$ a colouring of $K_{2k+5}$ may be \emph{balanced}, meaning
that every vertex has exactly $k+2$ neighbours of each colour. We treat
balanced colourings by double counting (Lemma~\ref{lem:balanced}). For the
others (Lemma~\ref{lem:unbalanced}) we start as in~\cite[Lemma~3.4]{LK26},
but we find the needed monochromatic hexagon by an elementary lemma
(Lemma~\ref{lem:bip}) instead of the bipartite Ramsey number
$b(C_6,C_6)=6$, and we replace their case analysis, which uses that $k$ is
odd. Our proof uses no computation. It also gives a second proof for odd
$k\ge5$ that avoids $b(C_6,C_6)=6$ (Remark~\ref{rem:range}). So every entry
of Table~\ref{tab:values} with $k\ge4$ now has a proof that uses neither a
computer search nor $b(C_6,C_6)=6$.

We first found the value $R(C_6^4)=13$ by an exhaustive SAT search of our
own, run with two solvers (Appendix~\ref{app:checks}). That search adds
constraints during the run and produces no proof certificate; the proof
below does not use it. Appendix~\ref{app:checks} summarises this and further
computer checks, and the code and data are archived at~\coderepo. The
survey of Radziszowski~\cite[Section~5.11]{Rad} lists further results on
Ramsey numbers of unicyclic graphs and no value of $R(C_6^k)$ for even
$k\ge4$. Question~\ref{q:general} asks whether Theorem~\ref{thm:main}
extends to longer even cycles.

\section{Preliminaries}\label{sec:prelim}

A \emph{colouring} is a red/blue colouring of the edges of a complete graph
or of a complete bipartite graph. For a vertex $x$ and a colour
$c\in\{\cR,\cB\}$, let $N_c(x)$ be the set of vertices joined to $x$ by an
edge of colour $c$, and let $d_c(x)=|N_c(x)|$. We write $N_R,N_B$ and
$d_R,d_B$ for the two colours. A \emph{$c$-path} or \emph{$c$-cycle} is one
whose edges all have colour $c$. We write a path or cycle as a sequence of
distinct vertices, for example $x_1x_2\cdots x_6x_1$. A \emph{hexagon} is a
cycle of length $6$, as a subgraph (not necessarily induced). We use the
following elementary fact repeatedly.
\begin{enumerate}[label=\textup{(F)},leftmargin=*]
\item\label{F} Two nonempty sets $P_1,P_2$ admit distinct elements
$p_1\in P_1$ and $p_2\in P_2$ unless $P_1=P_2$ and $|P_1|=1$.
\end{enumerate}

\begin{observation}\label{obs:extend}
Let $C$ be a $c$-coloured hexagon in a colouring and let $x\in V(C)$.
If $|N_c(x)\setminus V(C)|\ge k$, then the colouring contains a $c$-coloured
copy of $C_6^k$ with centre $x$.
\end{observation}

\begin{proof}
Add to $C$ the edges from $x$ to $k$ vertices of $N_c(x)\setminus V(C)$.
\end{proof}

\subsection*{A bipartite lemma}
Let $G$ be a bipartite graph with parts $L$ and $M$. A \emph{zigzag} is a
path $a_1b_1a_2b_2a_3$ with $a_1,a_2,a_3\in L$ and $b_1,b_2\in M$.

\begin{lemma}\label{lem:matching}
Let $G$ be a bipartite graph with parts $L$ and $M$, where $|L|\ge7$ and
$|M|\ge5$, and suppose that $G$ contains no zigzag. Then there are
$X\subseteq L$ and $U\subseteq M$ with $|X|=|U|=3$ such that every vertex of
$X\cup U$ has at most one neighbour in the other set. In other words, the
edges of $G$ between $X$ and $U$ form a matching.
\end{lemma}

\begin{proof}
Write $N(x)$ for the neighbourhood of $x$ in $G$. Call $b\in M$
\emph{small} if $|N(b)|\le1$ and \emph{big} otherwise. We first show:
\begin{enumerate}[label=\textup{(P)},leftmargin=*]
\item\label{P} If $b\ne b'$ are big vertices with a common neighbour $a$,
then $N(b)=N(b')=\{a,s\}$ for some vertex $s$.
\end{enumerate}
Indeed, the sets $N(b)\setminus\{a\}$ and $N(b')\setminus\{a\}$ are
nonempty. Distinct elements $a_1$ and $a_3$ of these sets would give the
zigzag $a_1bab'a_3$. So by~\ref{F} the two sets are the same
singleton $\{s\}$.

\emph{Case 1: at least three vertices of $M$ are small.} Let $U$ consist of
three of them. At most three edges meet $U$, so at most one vertex of $L$
has two or more neighbours in $U$. Let $X$ consist of three of the at least
six other vertices of $L$. Each vertex of $U$ has at most one neighbour at
all, and each vertex of $X$ has at most one neighbour in $U$.

\emph{Case 2: at most two vertices of $M$ are small.} Since $|M|\ge5$, at
least three vertices of $M$ are big.

\emph{Case 2a: some three big vertices $b_1,b_2,b_3$ have pairwise disjoint
neighbourhoods.} Choose $x_i\in N(b_i)$ for $i=1,2,3$. These vertices are
distinct. Put $X=\{x_1,x_2,x_3\}$ and $U=\{b_1,b_2,b_3\}$. Since the
neighbourhoods are disjoint, the only edges between $X$ and $U$ are the
edges $x_ib_i$.

\emph{Case 2b: otherwise.} Then two big vertices $b_1,b_2$ have a common
neighbour, so $N(b_1)=N(b_2)=\{s,t\}$ for some $s,t$ by~\ref{P}. Call
$w\in M\setminus\{b_1,b_2\}$ \emph{sparse} if
$|N(w)\setminus\{s,t\}|\le|L|-4$. Suppose that two vertices $w\ne w'$ are
not sparse. Each has at least $|L|-3\ge4$ neighbours in $L\setminus\{s,t\}$,
a set of $|L|-2$ elements, so they have a common neighbour. Both are big,
so~\ref{P} says that each has exactly two neighbours, a contradiction. Hence
at most one vertex of $M\setminus\{b_1,b_2\}$ is not sparse. As
$|M\setminus\{b_1,b_2\}|\ge3$, we can choose a sparse vertex $w$. Put
$U=\{b_1,b_2,w\}$. The set $L\setminus(\{s,t\}\cup N(w))$ has at least
$(|L|-2)-(|L|-4)=2$ elements. Take two of them, together with any third
vertex of $L\setminus\{s,t\}$, to form $X$. Then $|X|=3$, $X\cap\{s,t\}=
\varnothing$ and $|X\cap N(w)|\le1$. So $b_1$ and $b_2$ have no neighbour
in $X$, $w$ has at most one, and every vertex of $X$ has no neighbour in $U$
other than possibly $w$.
\end{proof}

\begin{lemma}\label{lem:bip}
Let $L$ and $M$ be disjoint sets with $|L|\ge7$ and $|M|\ge5$. Every
colouring of the complete bipartite graph with parts $L$ and $M$ contains a
red zigzag or a blue hexagon.
\end{lemma}

\begin{proof}
Suppose that there is no red zigzag. By Lemma~\ref{lem:matching},
applied to the red graph, there are $X\subseteq L$ and $U\subseteq M$ with
$|X|=|U|=3$ such that the red edges between $X$ and $U$ form a matching.
Extending this matching to a perfect matching between $X$ and $U$, we can
write $X=\{x_1,x_2,x_3\}$ and $U=\{u_1,u_2,u_3\}$ so that every red edge
between $X$ and $U$ is one of $x_1u_1$, $x_2u_2$ and $x_3u_3$. The hexagon
$x_1u_2x_3u_1x_2u_3x_1$ uses none of these three edges, so it is blue.
\end{proof}

\begin{remark}\label{rem:bip}
At this point Low and Kapbasov use the bipartite Ramsey number
$b(C_6,C_6)=6$ of Zhang, Sun and Wu~\cite[Theorem~2]{ZSW13}, which would
give Lemma~\ref{lem:bip} when $|M|\ge6$. The upper bound
$b(C_6,C_6)\le6$ is proved in~\cite[Lemma~2]{ZSW13}. That proof uses a list
of two colourings of $K_{5,5}$ without a monochromatic hexagon; we could
not find there a proof that the list is complete. Our enumeration confirms
it: up to permuting the vertices, exchanging the two parts and exchanging
the colours, these two colourings are the only ones
(Appendix~\ref{app:checks}). We found no other proof of $b(C_6,C_6)=6$ in
the literature. Our results do not depend on~\cite{ZSW13}.
\end{remark}

\begin{lemma}[{\cite[Theorem~3.6]{LK26}}]\label{lem:lower}
For every $k\ge1$, $R(C_6^k)\ge 2k+5$.
\end{lemma}

\begin{proof}
Split the vertex set of $K_{2k+4}$ into two sets of size $k+2$. Colour the
edges inside each set red and the edges between the sets blue. A red
$C_6^k$ is connected and has $k+6>k+2$ vertices, so it does not exist. The
blue graph is $K_{k+2,k+2}$, so a blue hexagon has three vertices in each
part. Each of its vertices therefore has only $(k+2)-3=k-1$ blue neighbours
off the hexagon, so no blue $C_6^k$ exists either.
\end{proof}

\section{Balanced colourings}\label{sec:balanced}

\begin{lemma}\label{lem:balanced}
Let $k\ge1$ and $h=k+2$. Suppose that every vertex of a colouring of
$K_{2k+5}$ has exactly $h$ red and $h$ blue neighbours. Then every vertex is
the centre of a monochromatic copy of $C_6^k$.
\end{lemma}

By the handshake lemma such colourings exist only for even $k$.

\begin{figure}[ht]
\centering
\begin{tikzpicture}[scale=0.82]
  \coordinate (v) at (2.6,1.55);
  \foreach \i in {1,...,6} {
    \coordinate (a\i) at (0,{-0.72*(\i-1)});
    \coordinate (b\i) at (5.2,{-0.72*(\i-1)});
  }
  \foreach \i in {1,...,6} \draw[blueT,cblue!45] (v)--(b\i);
  \foreach \i in {2,4,5,6} \draw[redE] (v)--(a\i);
  \foreach \i in {1,...,5} {
    \pgfmathtruncatemacro{\s}{\i+1}
    \foreach \j in {\s,...,6} {
      \pgfmathtruncatemacro{\g}{\j-\i}
      \pgfmathsetmacro{\lo}{0.38*\g}
      \ifnum\g=1 \draw[redT] (b\i)--(b\j);
      \else \draw[redT] (b\i) to[out=0,in=0,looseness=\lo] (b\j); \fi
    }
  }
  \foreach \i/\j in {1/2,3/4,5/6} \draw[blueE] (a\i) to[out=180,in=180,looseness=1.1] (a\j);
  \foreach \i in {2,4,5,6} \draw[redT] (a\i)--(b\i);
  \draw[redE,hl] (v)--(a1)--(b1)--(b2)--(b3)--(a3)--(v);
  \foreach \i in {1,...,6} {\node[vtx] at (a\i) {}; \node[vtx] at (b\i) {};}
  \node[vtx] at (v) {};
  \node[lbl,above=2pt] at (v) {$v$};
  \node[slbl,anchor=south west,xshift=6pt] at (a1) {$a$};
  \node[slbl,anchor=north west,xshift=6pt] at (a3) {$e$};
  \node[slbl,anchor=south east,xshift=-1pt] at (b1) {$x$};
  \node[slbl,anchor=south east,xshift=-1pt] at (b2) {$y$};
  \node[slbl,anchor=north east,xshift=-1pt] at (b3) {$z$};
  \draw[setbox] (-0.95,0.35) rectangle (0.75,-3.95);
  \draw[setbox] (4.5,0.35) rectangle (6.95,-3.95);
  \node[lbl] at (-0.28,-4.3) {$A=N_R(v)$};
  \node[lbl] at (5.88,-4.3) {$B=N_B(v)$};
\end{tikzpicture}
\caption{The configuration forced in the proof of Lemma~\ref{lem:balanced},
drawn for $h=6$ ($k=4$). Red edges are solid and blue edges dashed. The
blue edges inside $A$ form a perfect matching; the other edges inside $A$
are red and are not drawn. The set $B$ spans a red complete graph (thin arcs),
and the red edges between $A$ and $B$ form a perfect matching. The bold red
hexagon $vaxyzev$ and the $k=h-2$ other red edges from $v$ to $A$ form a red
$C_6^k$ centred at $v$, which gives the contradiction.}
\label{fig:balanced}
\end{figure}
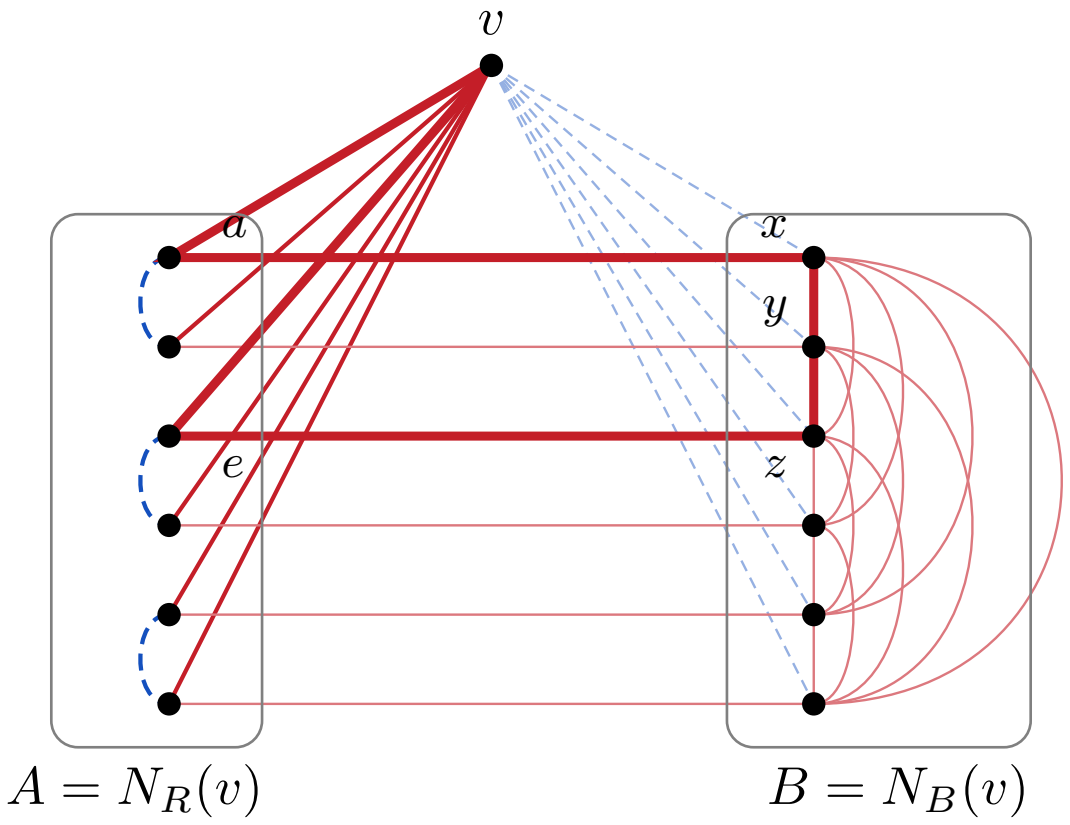

\begin{proof}
Fix a vertex $v$, and put $A=N_R(v)$ and $B=N_B(v)$, so $|A|=|B|=h\ge3$ and
$V=\{v\}\cup A\cup B$.

Suppose there is a red path $axyze$ with $a\ne e$ in $A$ and
$x,y,z\in B$. Then $vaxyzev$ is a red hexagon, and $v$ has $h-2=k$ red
neighbours in $A\setminus\{a,e\}$ off this hexagon. By
Observation~\ref{obs:extend}, $v$ is the centre of a red $C_6^k$. In the
same way, a blue path $bxyzb'$ with $b\ne b'$ in $B$ and $x,y,z\in A$ makes
$v$ the centre of a blue $C_6^k$. Assume for a contradiction that
\begin{equation}\label{eq:nopath}
\text{neither a red path } axyze \text{ nor a blue path } bxyzb' \text{ of
these forms exists.}
\end{equation}

\begin{claim}\label{cl:dich}
The red graph on $B$ is either a complete graph or a matching. The blue graph
on $A$ is either a complete graph or a matching.
\end{claim}

\begin{proof}
Let $y\in B$. As $vy$ is blue and $d_R(y)=h$,
\begin{equation}\label{eq:crossdeg}
|N_R(y)\cap A| = h-|N_R(y)\cap B|\ \ge\ h-(h-1)=1,
\end{equation}
with equality if and only if $y$ is red to every vertex of
$B\setminus\{y\}$. Call such a $y$ \emph{full}. If $xyz$ is a red path in
$B$ whose ends $x,z$ are not full, then $x$ and $z$ each have at least two
red neighbours in $A$. Hence we may choose distinct $a\in N_R(x)\cap A$ and
$e\in N_R(z)\cap A$. The red path $axyze$ contradicts~\eqref{eq:nopath}.

If no vertex of $B$ is full, then $B$ contains no red path $xyz$ at all. So
every vertex has red degree at most one inside $B$, and the red graph on $B$
is a matching. Otherwise let $y\in B$ be full. If some $x,z\in B$ were
joined by a blue edge, then neither $x$ nor $z$ would be full, and $xyz$
would be a red path with non-full ends, which is impossible. Hence $B$
spans a red complete graph. Exchanging the two colours (which exchanges the
roles of $A$ and $B$) gives the statement for the blue graph on $A$.
\end{proof}

Let $m_R$ be the number of red edges inside $B$ and $m_B$ the number of blue
edges inside $A$.

\begin{claim}\label{cl:count}
$m_R+m_B=h^2/2$.
\end{claim}

\begin{proof}
Every edge from $v$ to $B$ is blue, so summing red degrees over $B$ shows
that there are $h\cdot h-2m_R$ red edges between $A$ and $B$. Every edge
from $v$ to $A$ is red, so summing blue degrees over $A$ shows that there
are $h^2-2m_B$ blue edges between $A$ and $B$. Together these are all $h^2$
edges between $A$ and $B$, so $(h^2-2m_R)+(h^2-2m_B)=h^2$.
\end{proof}

A matching on $h$ vertices has at most $h/2$ edges and a complete graph has
$\binom h2$ edges. If both graphs in Claim~\ref{cl:dich} were matchings,
then $m_R+m_B\le h<h^2/2$. If both were complete, then
$m_R+m_B=h(h-1)>h^2/2$. Both inequalities use $h\ge3$. Hence exactly one of
them is complete, and the other has $h^2/2-\binom h2=h/2$ edges, so it is a
perfect matching. Exchanging the colours if necessary, we may assume that
$B$ spans a red complete graph and that the blue edges inside $A$ form a
perfect matching (Figure~\ref{fig:balanced}).

Now every $y\in B$ is full, so it has exactly one red neighbour in $A$
by~\eqref{eq:crossdeg}. Each $a\in A$ is red to $v$ and to the $h-2$
vertices of $A$ other than itself and its blue partner. Since $d_R(a)=h$, it
has exactly one red neighbour in $B$. Thus the red edges between $A$ and
$B$ form a perfect matching. Choose distinct $x,y,z\in B$ and let $a,e\in A$
be the red partners of $x$ and $z$. Then $a\ne e$ and $axyze$ is a red
path, contradicting~\eqref{eq:nopath}.
\end{proof}

\section{Unbalanced colourings}\label{sec:unbalanced}

\begin{lemma}\label{lem:unbalanced}
Let $k\ge4$. If some vertex of a colouring of $K_{2k+5}$ has at least $k+3$
neighbours of one colour, then the colouring contains a monochromatic copy
of $C_6^k$.
\end{lemma}

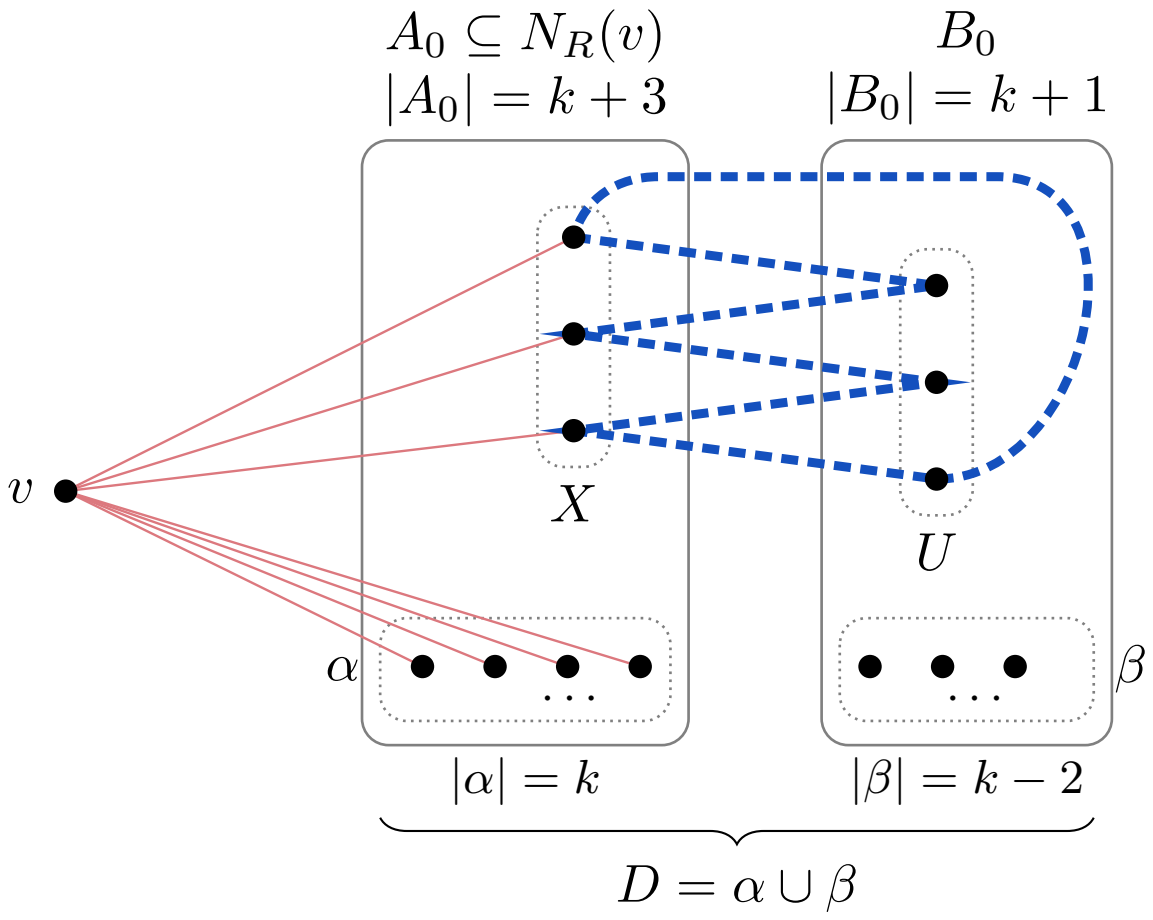
\begin{figure}[tbp]
\centering
\begin{tikzpicture}[scale=0.8]
  \coordinate (v) at (-1.6,-1.55);
  \foreach \i/\y in {1/0.55,2/-0.25,3/-1.05} \coordinate (x\i) at (2.6,\y);
  \foreach \i/\xx in {1/1.35,2/1.95,3/2.55,4/3.15} \coordinate (al\i) at (\xx,-3.0);
  \foreach \i/\y in {1/0.15,2/-0.65,3/-1.45} \coordinate (u\i) at (5.6,\y);
  \foreach \i/\xx in {1/5.05,2/5.65,3/6.25} \coordinate (be\i) at (\xx,-3.0);
  \draw[setbox] (0.85,1.35) rectangle (3.55,-3.65);
  \draw[setbox] (4.65,1.35) rectangle (7.05,-3.65);
  \draw[setbox,densely dotted] (1.0,-2.6) rectangle (3.4,-3.45);
  \draw[setbox,densely dotted] (4.8,-2.6) rectangle (6.9,-3.45);
  \draw[setbox,densely dotted] (2.3,0.8) rectangle (2.9,-1.35);
  \draw[setbox,densely dotted] (5.3,0.45) rectangle (5.9,-1.75);
  \foreach \t in {x1,x2,x3,al1,al2,al3,al4} \draw[redT] (v)--(\t);
  \draw[blueE,hl] (x1)--(u1)--(x2)--(u2)--(x3)--(u3);
  \draw[blueE,hl] (u3) to[out=0,in=0,looseness=1.3] (6.1,1.05) -- (3.3,1.05)
     to[out=180,in=75] (x1);
  \foreach \t in {x1,x2,x3,u1,u2,u3,al1,al2,al3,al4,be1,be2,be3} \node[vtx] at (\t) {};
  \node[vtx] at (v) {};
  \node[lbl,left=2pt] at (v) {$v$};
  \node[slbl] at (2.6,-3.27) {$\cdots$};
  \node[slbl] at (5.95,-3.27) {$\cdots$};
  \node[lbl] at (2.6,-1.65) {$X$};
  \node[lbl] at (5.6,-2.05) {$U$};
  \node[lbl,left] at (1.0,-3.02) {$\alpha$};
  \node[lbl,right] at (6.9,-3.02) {$\beta$};
  \node[lbl,align=center] at (2.2,1.95) {$A_0\subseteq N_R(v)$\\ $|A_0|=k+3$};
  \node[lbl,align=center] at (5.85,1.95) {$B_0$\\ $|B_0|=k+1$};
  \node[slbl] at (2.2,-3.95) {$|\alpha|=k$};
  \node[slbl] at (5.85,-3.95) {$|\beta|=k-2$};
  \draw[decorate,decoration={brace,amplitude=5pt,mirror}]
    (1.0,-4.25) -- node[below=5pt,lbl] {$D=\alpha\cup\beta$} (6.9,-4.25);
\end{tikzpicture}
\caption{The setup in Steps~1--2 of the proof of
Lemma~\ref{lem:unbalanced}. Red edges are solid and blue edges dashed. The
vertex $v$ is red to all of $A_0$; its edges to $B_0$ may have either
colour. Lemma~\ref{lem:bip}, applied with $L=A_0$ and $M=B_0$, yields
the blue hexagon $C$ (bold) with $V(C)=X\cup U$, where $X\subseteq A_0$ and
$U\subseteq B_0$. The remaining vertices other than $v$ form
$D=\alpha\cup\beta$.}
\label{fig:setup}
\end{figure}

\begin{proof}
We proceed in seven steps. Throughout, $V$ denotes the vertex set of
$K_{2k+5}$. Steps~1--3 follow the proof of~\cite[Lemma~3.4]{LK26}, whose
notation $\alpha,\beta$ we adopt, except that Step~2 uses
Lemma~\ref{lem:bip} instead of $b(C_6,C_6)=6$.

\smallskip\noindent\textbf{Step 1: Setup.} Exchanging the colours if
necessary, we may assume that a vertex $v$ satisfies $d_R(v)\ge k+3$. Fix
$A_0\subseteq N_R(v)$ with $|A_0|=k+3$, and let
$B_0=V\setminus(A_0\cup\{v\})$, so $|B_0|=k+1$. The set $B_0$ may contain red
neighbours of $v$. Call a red hexagon \emph{good} if it passes through $v$
and has at most three vertices in $A_0$. If $C$ is good, then
$|N_R(v)\setminus V(C)|\ge|A_0\setminus V(C)|\ge k$, so
by Observation~\ref{obs:extend}
\begin{equation}\label{eq:good}
\text{a good hexagon yields a red } C_6^k \text{ with centre } v.
\end{equation}
Assume for a contradiction that the colouring contains no monochromatic
$C_6^k$. In particular, there is no good hexagon.

\smallskip\noindent\textbf{Step 2: A blue hexagon between $A_0$ and
$B_0$.} Since $|A_0|=k+3\ge7$ and $|B_0|=k+1\ge5$, Lemma~\ref{lem:bip}
applies with $L=A_0$ and $M=B_0$. A red zigzag
$a_1b_1a_2b_2a_3$ with $a_i\in A_0$ and $b_i\in B_0$ would give the good
hexagon $va_1b_1a_2b_2a_3v$, because $va_1$ and $va_3$ are red. Hence there
is a blue hexagon $C$ with three vertices in $A_0$ and three in $B_0$. Let
$X=V(C)\cap A_0$ and $U=V(C)\cap B_0$, and put
\[
\alpha=A_0\setminus X,\qquad \beta=B_0\setminus U,\qquad
D=\alpha\cup\beta .
\]
Then $|\alpha|=k$, $|\beta|=k-2\ge2$, $|D|=2k-2$, and $V$ is the disjoint
union of $V(C)=X\cup U$, $D$ and $\{v\}$ (Figure~\ref{fig:setup}).

\smallskip\noindent\textbf{Step 3: Red degrees into $D$.} For
$z\in X\cup U$ let
\[
S_z=N_R(z)\cap D\qquad\text{and}\qquad H_z=S_z\cap\alpha .
\]
By Observation~\ref{obs:extend} applied to the blue hexagon $C$, each
$z\in X\cup U$ has at most $k-1$ blue neighbours among the $2k-1$ vertices
of $D\cup\{v\}=V\setminus V(C)$, hence at least $k$ red ones. Since
$|\beta|=k-2$, it follows that, for every $z\in X\cup U$,
\begin{equation}\label{eq:deg}
|S_z|\ge k-1,\qquad H_z\ne\varnothing,\qquad\text{and}\qquad
|S_z|=k-1\implies zv\text{ is red}.
\end{equation}

\smallskip\noindent\textbf{Step 4: An exchange restriction.}
\begin{claim}\label{cl:exchange}
Let $u,w\in U$ be distinct and $t\in S_u\cap S_w$. Then there are no
distinct $a\in H_u\setminus\{t\}$ and $a'\in H_w\setminus\{t\}$.
Consequently:
\begin{enumerate}[label=\textup{(R\arabic*)},leftmargin=*]
\item\label{R1} if $S_u\cap S_w\cap\beta\ne\varnothing$, then
$H_u=H_w$ and $|H_u|=1$;
\item\label{R2} if $S_u\cap S_w\cap\alpha\ne\varnothing$ and
$|H_u|,|H_w|\ge2$, then $H_u=H_w$ and $|H_u|=2$.
\end{enumerate}
\end{claim}

\begin{proof}
For such $a,a'$, the hexagon $vautwa'v$ is red. Its six vertices are
distinct, because $u,w\in U$, the vertices $a,a',t\in D$ are distinct, and
$v$ lies in neither set. Its vertices in $A_0$ are $a$, $a'$ and possibly
$t$. So it is good, which is impossible. For \ref{R1} take $t\in\beta$.
Then $H_u\setminus\{t\}=H_u$ and $H_w\setminus\{t\}=H_w$ are nonempty
by~\eqref{eq:deg}, and \ref{F} gives the conclusion. For \ref{R2} take
$t\in S_u\cap S_w\cap\alpha$. Then $t\in H_u\cap H_w$, and the sets
$H_u\setminus\{t\}$ and $H_w\setminus\{t\}$ are nonempty, so by \ref{F} they
are the same singleton $\{s\}$. Hence $H_u=H_w=\{s,t\}$.
\end{proof}

\smallskip\noindent\textbf{Step 5: Singletons.} Call $u\in U$ a
\emph{singleton} if $|H_u|=1$.

\begin{claim}\label{cl:singleton}
\textup{(a)} If $u\in U$ is a singleton, then $\beta\subseteq S_u$,
$|S_u|=k-1$, and $uv$ is red.
\textup{(b)} All singletons in $U$ have the same set $H_u$.
\end{claim}

\begin{proof}
(a) By~\eqref{eq:deg}, $|S_u\cap\beta|\ge(k-1)-1=k-2=|\beta|$. Hence
$\beta\subseteq S_u$ and $|S_u|=k-1$, so $uv$ is red by~\eqref{eq:deg}.
(b) Two singletons both contain $\beta\ne\varnothing$, so \ref{R1} applies.
\end{proof}

\smallskip\noindent\textbf{Step 6: Non-singletons have disjoint red
neighbourhoods in $D$.}

\begin{claim}\label{cl:disjoint}
If $u,w\in U$ are distinct non-singletons, then $S_u\cap S_w=\varnothing$.
\end{claim}

\begin{proof}
Suppose $S_u\cap S_w\ne\varnothing$. By \ref{R1} the two sets do not meet
in $\beta$ (otherwise $|H_u|=1$, but $u$ is not a singleton), so they meet
in $\alpha$, and by \ref{R2} $H_u=H_w=\{a,a'\}$ for some $a,a'\in\alpha$. By~\eqref{eq:deg},
$S_u\cap\beta$ and $S_w\cap\beta$ each have at least $k-3$ elements, and
they are disjoint subsets of $\beta$. Hence $2(k-3)\le k-2$, that is,
$k\le4$. This is a contradiction when $k\ge5$.

Let $k=4$, so $\beta=\{p,q\}$. The sets $S_u\cap\beta$ and $S_w\cap\beta$
are disjoint and nonempty, so after renaming they are $\{p\}$ and $\{q\}$.
Together with $S_u\cap\alpha=H_u=\{a,a'\}=S_w\cap\alpha$ this gives
$S_u=\{a,a',p\}$ and $S_w=\{a,a',q\}$. Both have size $k-1=3$, so $uv$ and $wv$ are red
by~\eqref{eq:deg}. Let $z$ be the third vertex of $U$, which may or may not
be a singleton, and let $T=S_z\cap\{a,a',p,q\}$.

\emph{Case $|T|\ge2$.} The sets $T\cap S_u=T\setminus\{q\}$ and
$T\cap S_w=T\setminus\{p\}$ are nonempty and their union $T$ has at least
two elements. So by \ref{F} there are distinct $s\in T\cap S_u$ and
$t\in T\cap S_w$. The hexagon $vusztwv$ is red, its vertices are distinct,
and at most two of them ($s$ and $t$) lie in $A_0$. So it is good, a
contradiction.

\emph{Case $|T|\le1$.} The set $D\setminus\{a,a',p,q\}=\alpha\setminus\{a,a'\}$
has exactly two elements, say $c,c'$. Since $S_z\subseteq\{c,c'\}\cup T$ and
$|S_z|\ge3$, we get $|T|=1$ and $S_z=\{c,c',r\}$ with $T=\{r\}$. If $r\in\{p,q\}$, then $S_z$
meets $S_u$ or $S_w$ in $\beta$, and \ref{R1} gives $|H_z|=1$, contrary to
$\{c,c'\}\subseteq H_z$. If $r\in\{a,a'\}$, then $S_z\cap S_u\cap\alpha\ni
r$ with $|H_z|=3$ and $|H_u|=2$, contrary to \ref{R2}.
\end{proof}

\smallskip\noindent\textbf{Step 7: Counting singletons.} Let $\sigma$ be the
number of singletons in $U$. We derive a contradiction for each value of
$\sigma$, treating $\sigma=2$ last because it needs the most work.

\emph{Case $\sigma=0$.} By Claim~\ref{cl:disjoint}, the three sets $S_u$
($u\in U$) are pairwise disjoint subsets of $D$, each of size at least
$k-1$. Hence $3(k-1)\le|D|=2k-2$, which is false.

\emph{Case $\sigma=1$.} Let $u$ be the singleton. If a non-singleton $w$
satisfied $S_w\cap\beta\ne\varnothing$, then $S_w$ and
$S_u\supseteq\beta$ would meet in $\beta$, and \ref{R1} would make $w$ a
singleton. So the two non-singletons have disjoint sets $S_w\subseteq\alpha$
of size at least $k-1$, and $2(k-1)\le|\alpha|=k$, which is false.

\emph{Case $\sigma=3$.} Let $U=\{u_1,u_2,u_3\}$ and choose distinct
$p,q\in\beta$. By Claim~\ref{cl:singleton}(a), $vu_1pu_2qu_3v$ is a red
hexagon with no vertex in $A_0$. It is good, a contradiction.

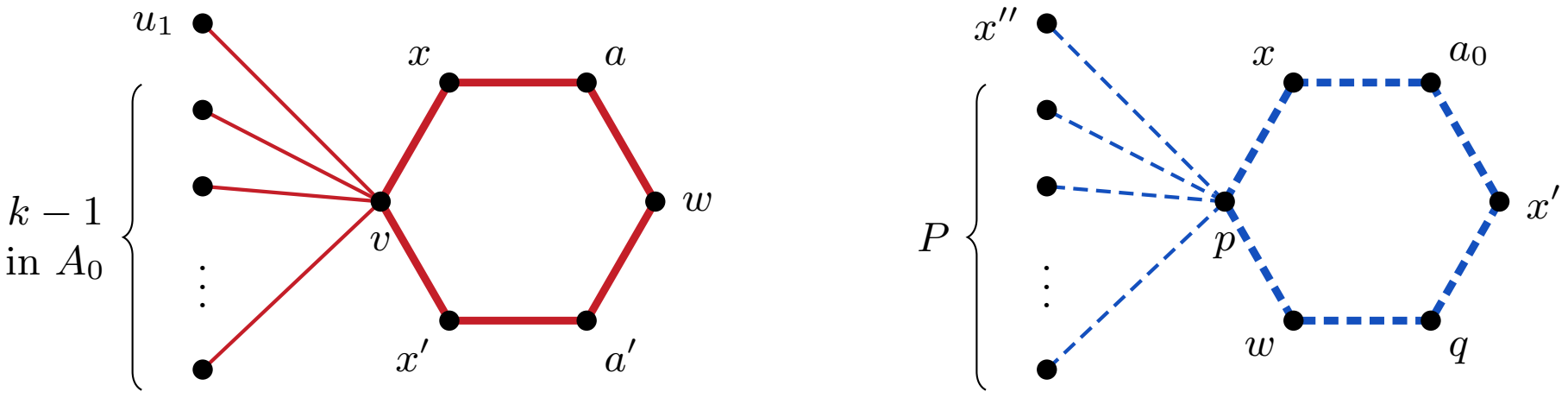
\begin{figure}[ht]
\centering
\begin{tikzpicture}[scale=0.78]
  \begin{scope}
    \foreach \nm/\ang in {v/180,x/120,a/60,w/0,ap/-60,xp/-120}
      \coordinate (R\nm) at ($(2.75,-1.75)+(\ang:1.35)$);
    \draw[redE,hl] (Rv)--(Rx)--(Ra)--(Rw)--(Rap)--(Rxp)--cycle;
    \foreach \t/\y in {M1/0.0,M2/-0.85,M3/-1.6,M4/-3.4} \coordinate (\t) at (-0.35,\y);
    \foreach \t in {M1,M2,M3,M4} \draw[redE] (Rv)--(\t);
    \foreach \t in {Rv,Rx,Ra,Rw,Rap,Rxp,M1,M2,M3,M4} \node[vtx] at (\t) {};
    \node[slbl] at (-0.35,-2.45) {$\vdots$};
    \node[slbl,anchor=north,yshift=-3pt] at (Rv) {$v$};
    \node[slbl,anchor=south east] at (Rx) {$x$};
    \node[slbl,anchor=south west] at (Ra) {$a$};
    \node[slbl,anchor=west,xshift=2pt] at (Rw) {$w$};
    \node[slbl,anchor=north west] at (Rap) {$a'$};
    \node[slbl,anchor=north east] at (Rxp) {$x'$};
    \node[slbl,anchor=east,xshift=-2pt] at (M1) {$u_1$};
    \draw[decorate,decoration={brace,amplitude=4pt,mirror}] (-0.95,-0.6) --
      node[left=4pt,slbl,align=center] {$k-1$\\ in $A_0$} (-0.95,-3.6);
    \node[lbl] at (2.1,-5.35) {(i) red $C_6^k$ centred at $v$};
  \end{scope}
  \begin{scope}[xshift=8.3cm]
    \foreach \nm/\ang in {p/180,x/120,a0/60,xp/0,q/-60,w/-120}
      \coordinate (H\nm) at ($(2.75,-1.75)+(\ang:1.35)$);
    \draw[blueE,hl] (Hp)--(Hx)--(Ha0)--(Hxp)--(Hq)--(Hw)--cycle;
    \foreach \t/\y in {L1/0.0,L2/-0.85,L3/-1.6,L4/-3.4} \coordinate (\t) at (-0.35,\y);
    \foreach \t in {L1,L2,L3,L4} \draw[blueE] (Hp)--(\t);
    \foreach \t in {Hp,Hx,Ha0,Hxp,Hq,Hw,L1,L2,L3,L4} \node[vtx] at (\t) {};
    \node[slbl] at (-0.35,-2.45) {$\vdots$};
    \node[slbl,anchor=north,yshift=-3pt] at (Hp) {$p$};
    \node[slbl,anchor=south east] at (Hx) {$x$};
    \node[slbl,anchor=south west] at (Ha0) {$a_0$};
    \node[slbl,anchor=west,xshift=2pt] at (Hxp) {$x'$};
    \node[slbl,anchor=north west] at (Hq) {$q$};
    \node[slbl,anchor=north east] at (Hw) {$w$};
    \node[slbl,anchor=east,xshift=-2pt] at (L1) {$x''$};
    \draw[decorate,decoration={brace,amplitude=4pt,mirror}] (-0.95,-0.6) -- node[left=4pt,slbl] {$P$} (-0.95,-3.6);
    \node[lbl] at (2.1,-5.35) {(ii) blue $C_6^k$ centred at $p$};
  \end{scope}
\end{tikzpicture}
\caption{The case $\sigma=2$ of Step~7 (two singletons $u_1,u_2$ and one
non-singleton $w$). Red edges are solid and blue edges dashed. (i)~The
ending used in the proof. The bold red hexagon $v\,x\,a\,w\,a'\,x'\,v$,
together with the red edges from $v$ to the $k-1$ vertices of $A_0$ off it
and to $u_1$, is a red $C_6^k$ centred at $v$. (ii)~The alternative ending
of Remark~\ref{rem:redfinish}, with $P=\alpha\setminus\{a_0\}$. The bold
blue hexagon $p\,x\,a_0\,x'\,q\,w\,p$, together with the blue edges from $p$
to the third vertex $x''$ of $X$ and to the $k-1$ vertices of $P$, is a blue
$C_6^k$ centred at $p$.}
\label{fig:twosingletons}
\end{figure}

\emph{Case $\sigma=2$.} Write $U=\{u_1,u_2,w\}$ with singletons
$u_1,u_2$. By Claim~\ref{cl:singleton}(a), $u_1$ and $u_2$ are red to $v$
and to all of $\beta$. Figure~\ref{fig:twosingletons}(i) illustrates this
case.

\begin{enumerate}[label=\textup{(T\arabic*)},leftmargin=*]
\item\label{T1} $S_w\cap\beta=\varnothing$, as in the case $\sigma=1$.
\item\label{T2} $S_x\cap\beta=\varnothing$ for every $x\in X$. Indeed, if
$xp$ were red with $p\in\beta$, then for any $q\in\beta\setminus\{p\}$ the
hexagon $vxpu_1qu_2v$ would be red by Claim~\ref{cl:singleton}(a). It has
the single vertex $x$ in $A_0$, so it is good.
\end{enumerate}
By \ref{T1}, \ref{T2} and~\eqref{eq:deg}, every $z\in X\cup\{w\}$
satisfies $H_z=S_z\subseteq\alpha$ and $|H_z|\ge k-1$. Choose distinct
$x,x'\in X$. As $|\alpha|=k$, each of $H_x\cap H_w$ and $H_{x'}\cap H_w$ has
at least $2(k-1)-k=k-2\ge2$ elements. So by~\ref{F} there are distinct
$a\in H_x\cap H_w$ and $a'\in H_{x'}\cap H_w$. Then
\[
C'=v\,x\,a\,w\,a'\,x'\,v
\]
is a red hexagon. The edges $vx$ and $vx'$ are red because
$X\subseteq A_0$, and the other four edges are red by the choice of $a$ and
$a'$. The vertices of $C'$ in $A_0$ are $x,a,a',x'$, so $v$ is red to the
$(k+3)-4=k-1$ vertices of $A_0$ off $C'$. By Claim~\ref{cl:singleton}(a),
$v$ is also red to $u_1$, which is not on $C'$. Hence
$|N_R(v)\setminus V(C')|\ge k$, and by Observation~\ref{obs:extend} $v$ is
the centre of a red $C_6^k$, a contradiction.

Every value of $\sigma$ leads to a contradiction, which proves the lemma.
\end{proof}

\begin{remark}\label{rem:redfinish}
The proof of Lemma~\ref{lem:unbalanced} shows a little more. Let $v$ have
red degree at least $k+3$, and let $C$ be the blue hexagon of Step~2. Then
some vertex of $C$ is the centre of a blue $C_6^k$, or $v$ is the centre of
a red $C_6^k$. Indeed, the proof uses only that neither kind of copy exists.

The case $\sigma=2$ can also be finished with a blue copy centred in $\beta$
(Figure~\ref{fig:twosingletons}(ii)). By Claim~\ref{cl:singleton}(b),
$H_{u_1}=H_{u_2}=\{a_0\}$ for some $a_0\in\alpha$; put
$P=\alpha\setminus\{a_0\}$, so $|P|=k-1$. Recall from the proof that every
$z\in X\cup\{w\}$ is red to all but at most one vertex of $\alpha$.
\begin{itemize}[leftmargin=*]
\item The edge $wa_0$ is blue. Otherwise take $x\in X$. Since $|P|\ge3$,
$x$ and $w$ have a common red neighbour $a\in P$, and $vxawa_0u_1v$ is a
good hexagon. Hence $S_w=P$, and $wv$ is red by~\eqref{eq:deg}.
\item Every edge from $X$ to $a_0$ is blue. Otherwise $x\in X$ is red to
$a_0$ and to some $a\in P$, and $vu_1a_0xawv$ is a good hexagon.
\item Every edge between $\beta$ and $P$ is blue. Otherwise a red edge $pa$
with $p\in\beta$, $a\in P$ gives the good hexagon $vapu_1qu_2v$ for any
$q\in\beta\setminus\{p\}$.
\end{itemize}
Now take distinct $p,q\in\beta$ and distinct $x,x'\in X$. The hexagon
$p\,x\,a_0\,x'\,q\,w\,p$ is blue by \ref{T1}, \ref{T2} and the second
item. The vertex $p$ is blue to the third vertex $x''$ of $X$ by \ref{T2}
and to all of $P$ by the third item. These $k$ vertices lie off the
hexagon, so $p$ is the centre of a blue $C_6^k$.
\end{remark}

\begin{remark}[The range of $k$]\label{rem:range}
The proof of Lemma~\ref{lem:unbalanced} does not use the parity of $k$. It
uses $k\ge4$ in four places. In Step~2, Lemma~\ref{lem:bip} needs
$|A_0|=k+3\ge7$ and $|B_0|=k+1\ge5$. In Step~6, for $k\le3$ the inequality
$2(k-3)\le k-2$ gives no contradiction, and the separate argument for $k=4$
does not apply. In the cases $\sigma=3$ and $\sigma=2$, two distinct
vertices of $\beta$ are chosen, so $|\beta|=k-2\ge2$ is needed. In the case
$\sigma=2$, the two intersections need $k-2\ge2$ elements. The blue ending
in Remark~\ref{rem:redfinish} also needs $|P|=k-1\ge3$. At $k=3$, where
$|A_0|=6$ and $|B_0|=4$, the conclusions of Lemmas~\ref{lem:matching}
and~\ref{lem:bip} still hold, but only by computer
(Appendix~\ref{app:checks}: for Lemma~\ref{lem:bip} with DRAT certificates,
for Lemma~\ref{lem:matching} by an uncertified enumeration). The other
obstacles remain.

For odd $k$ no colouring of $K_{2k+5}$ is balanced, since a
$(k+2)$-regular graph on $2k+5$ vertices would have an odd degree sum. So
Lemma~\ref{lem:unbalanced} alone gives $R(C_6^k)\le 2k+5$ for odd $k\ge5$.
This is a second proof of~\cite[Theorem~3.8]{LK26} for odd $k\ge5$, and
unlike the proof there it does not use $b(C_6,C_6)=6$. The lemma is false for $k=2$. Take the
red graph $K_7\cup K_2$ on nine vertices and colour every other edge blue.
Each vertex of $K_7$ has red degree $6\ge k+3$. Yet there is no red $C_6^2$,
since it would need $8$ vertices in one red component. There is no blue
$C_6^2$ either, because the blue graph $K_{7,2}$ has no hexagon. This is
consistent with $R(C_6^2)=10$.
\end{remark}

\section{Proof of the Main Theorem}\label{sec:proof}

\begin{proof}[Proof of Theorem~\ref{thm:main}]
Let $k\ge4$ be even. The lower bound $R(C_6^k)\ge2k+5$ is
Lemma~\ref{lem:lower}. For the upper bound, consider a colouring of
$K_{2k+5}$. Every vertex $x$ satisfies $d_R(x)+d_B(x)=2k+4$. If
$d_R(x)=d_B(x)=k+2$ for every $x$, the colouring is balanced and
Lemma~\ref{lem:balanced} yields a monochromatic $C_6^k$. Otherwise some
vertex has at least $k+3$ neighbours in one colour, and
Lemma~\ref{lem:unbalanced} yields a monochromatic $C_6^k$. Hence
$R(C_6^k)\le 2k+5$.
\end{proof}

\section{Concluding remarks}\label{sec:remarks}

Theorem~\ref{thm:main} and Corollary~\ref{cor:all} complete the
determination of $R(C_6^k)$. The proof also explains why $k=2$ behaves
differently: Lemma~\ref{lem:balanced} holds for $k=2$, but
Lemma~\ref{lem:unbalanced} fails there (Remark~\ref{rem:range}).

For longer even cycles, Theorem~3.6 of~\cite{LK26} gives
$R(C_n^k)\ge 2k+n-1$ for all even $n\ge4$ and $k\ge1$. For $k\ge n/2$,
Conjecture~4.2 of~\cite{LK26}, combined with Harary's formula, predicts
the value $2k+n-1$ when $k+n/2$ is even and $2k+n$ when $k+n/2$ is odd. In
$K_{2k+n-1}$ every vertex has degree $2k+n-2$. By the handshake lemma, a
balanced colouring, with $k+n/2-1$ neighbours of each colour at every
vertex, exists exactly when $k+n/2$ is odd. So the conjectured value $2k+n$
is predicted exactly when balanced colourings of $K_{2k+n-1}$ exist. For
$n=6$ these are the even $k$, and Theorem~\ref{thm:main} shows that the
value is $2k+n-1$ there as well. For other even $n$, the values known to us
are $R(C_4^k)$ for all $k$~\cite[Theorem~4]{LK23} and $R(C_n^k)=3n/2-1+k$
for $1\le k\le\lceil(n+1)/4\rceil$~\cite[Theorem~3.13]{LK26}. As far as we
know, the range $k\ge n/2$ is open for every even $n\ge8$. This suggests the following question.

\begin{question}\label{q:general}
Let $n\ge8$ be even and let $k\ge n/2$ with $k+n/2$ odd. Is
$R(C_n^k)=2k+n-1$? Equivalently, does closing the broom $B_{k,n}$ into
$C_n^k$ leave the Ramsey number unchanged? Here $k+n/2$ odd forces
$k\ge n/2+1$, so $4\le n\le2k-2$ and~\cite[Theorem~2]{YL16} gives
$R(B_{k,n})=2k+n-1$.
\end{question}

Other natural next problems are the off-diagonal numbers
$R(C_6^k,C_6^m)$ and cycles with pendant edges at several vertices.

\begin{table}[t]
\centering
\small
\renewcommand{\arraystretch}{1.15}
\begin{tabular}{@{}>{\raggedright\arraybackslash}p{0.17\textwidth}%
>{\raggedright\arraybackslash}p{0.43\textwidth}%
>{\raggedright\arraybackslash}p{0.355\textwidth}@{}}
\toprule
Statement & Check & Outcome\\
\midrule
Lemma~\ref{lem:matching} & Enumeration of all graphs without a zigzag, for
$(|L|,|M|)=(7,5),(8,5),(8,6)$ and, outside the hypotheses, $(6,4),(6,5),(7,4)$
& No counterexample among $17\,454$, $25\,594$, $219\,752$ and
$1\,592$, $11\,299$, $2\,298$ sequences\\
Lemma~\ref{lem:bip} & SAT for $(|L|,|M|)=(6,4)$, $(6,5)$, $(7,5)$, $(7,6)$,
$(8,6)$, $(8,7)$, $(9,7)$, $(10,8)$, $(11,9)$ & UNSAT; DRAT proofs verified\\
$b(C_6,C_6)\le6$ \newline (Remark~\ref{rem:bip}) & SAT for $K_{6,5}$
($30$ variables, $2\,400$ clauses) and $K_{6,6}$; enumeration of the
colourings of $K_{5,5}$, $K_{6,5}$ and $K_{6,6}$ & UNSAT, DRAT proofs
verified; $240$ sequences for $K_{5,5}$, forming two isomorphism classes,
which are the two colourings listed in~\cite[Lemma~2]{ZSW13}; none for
$K_{6,5}$ or $K_{6,6}$\\
Lemma~\ref{lem:balanced} & SAT, $k=2,4,6,8,10$: every vertex has red degree
$k+2$, $N_R(v)$ and $N_B(v)$ fixed, the paths in~\eqref{eq:nopath}
forbidden & UNSAT, DRAT proofs verified; SAT without the clauses forbidding
these paths ($k=4,6$)\\
Lemma~\ref{lem:unbalanced} & Lazy, $k=4$: vertex $0$ red to seven vertices
of $K_{13}$, every monochromatic $C_6^4$ forbidden & UNSAT\\
Proof of \newline Lemma~\ref{lem:unbalanced} & Lazy, $k=4,5,6$, conditional
on Steps~1--3: the blue hexagon of Step~2 fixed, the degree conditions
behind~\eqref{eq:deg} imposed; good hexagons and red copies of $C_6^k$
centred at $v$ forbidden & UNSAT; SAT if red copies centred at $v$ are
allowed\\
$R(C_6^4)=13$ & Lazy, $K_{13}$, split by the maximum colour degree
$r=6,\dots,12$, with both solvers & All $14$ runs UNSAT; $K_{12}$ has a
colouring without a monochromatic $C_6^4$\\
$R(C_6^2)=10$ & The same search on $K_{10}$ ($r=5,\dots,9$) and on $K_9$ &
UNSAT for $K_{10}$; SAT for $K_9$\\
Lemma~\ref{lem:lower} & Direct search, $k=2,4,6,8$ & No monochromatic
$C_6^k$\\
\bottomrule
\end{tabular}
\caption{Computer checks. None of them is used in the proofs.}
\label{tab:checks}
\end{table}

\section*{Acknowledgements and declarations}
The author thanks R.~M.~Low and A.~Kapbasov for their paper~\cite{LK26},
which posed the problem.

\emph{Use of AI tools.} The author used large language models as
assistants: Claude (Anthropic), including Claude Opus~5.5, and GPT models
(OpenAI), including GPT-6.2. They were used for literature searches, for
drafting and typesetting, for proposing and checking proof steps, for
simulated peer review, and for writing the verification code in the
repository. The author checked every proof in this paper line by line by
hand, reviewed and ran all of the code, and checked every cited statement
and theorem number against the original papers. The author takes full
responsibility for the content of this paper.

\emph{Funding.} This research received no external funding.

\emph{Competing interests.} The author declares no competing interests.

\emph{Data and code availability.} Code (MIT licence) and data (CC~BY~4.0)
are at~\coderepo, commit~\codecommit; see Appendix~\ref{app:checks}.

\appendix
\section{Computer checks}\label{app:checks}

The proofs in this paper use no computation. As independent confirmation
we ran the checks summarised in Table~\ref{tab:checks}. The code, the logs
of every run, and the CNF formulas and DRAT proofs are at~\coderepo, commit
\codecommit, under the MIT licence (code) and CC~BY~4.0 (data). A single
script there reproduces all results, and the repository's README gives the
encodings, instance sizes and runtimes. We used Python~3.13.12 and
PySAT~1.9.dev25~\cite{PySAT}, a pre-release that the repository pins in a
lock file, with the solvers CaDiCaL~1.5.3~\cite{CaDiCaL} and
Glucose~4.1~\cite{Glucose}, and the proof checker drat-trim~\cite{DRATtrim}.
All runs used one core of an Apple~M3 laptop with $8$\,GB of memory. The
whole script takes about eight minutes.

In the SAT encodings each edge is a Boolean variable, true if the edge is
red. When a single CNF formula is unsatisfiable, the solver's DRAT proof was
checked by drat-trim. The searches marked \emph{lazy} add constraints during
the run. Whenever the solver returns a colouring that contains a
monochromatic $C_6^k$ with centre $c$, colour $\gamma$ and hexagon $C$, we
add the constraint that if $C$ has colour $\gamma$, then $c$ has at most
$k-1$ neighbours of colour $\gamma$ off $C$. Each such constraint holds in
every colouring without a monochromatic $C_6^k$, so a final UNSAT answer is
a proof, but it comes without a certificate. The enumerations list the
neighbourhoods of the vertices of $L$ in nondecreasing order, which loses no
generality; the counts in Table~\ref{tab:checks} are numbers of such
sequences. In the search by maximum colour degree $r$, vertex $0$ is red
exactly to $1,\dots,r$ and every colour degree is at most $r$.


\end{document}